%% file: main.tex
\documentclass[10pt,journal,letterpaper]{IEEEtran}
\usepackage[T1]{fontenc}
\usepackage{amsmath,amssymb,graphicx,booktabs,cite}
\usepackage[hidelinks]{hyperref}
\ifdefined\pdfgentounicode
  \input{glyphtounicode}
\fi
\newcommand{\PaperTitle}{When Does Tracking Error Vanish in Regularized Zeroing Neural Networks With Periodic Inputs?}
\hypersetup{pdftitle={\PaperTitle},
  pdfsubject={IEEE Transactions on Neural Networks and Learning Systems, Brief Paper},
  pdfkeywords={Periodic tracking, steady-state error, Tikhonov regularization, time-varying matrix equations, zeroing neural networks}}
\newtheorem{lemma}{Lemma}
\newtheorem{theorem}{Theorem}
\newtheorem{corollary}{Corollary}
\newcommand{\R}{\mathbb{R}}
\newcommand{\K}{\mathcal{K}}
\newcommand{\Sol}{\mathcal{S}}
\newcommand{\Err}{\mathcal{E}}
\newcommand{\one}{\mathbf{1}}
\newcommand{\tr}{^{\top}}
\newcommand{\norm}[1]{\lVert #1\rVert}
\newcommand{\rms}[1]{\norm{#1}_T}
\newcommand{\ip}[2]{\langle #1,#2\rangle_T}
\newcommand{\dt}{\,\mathrm{d}t}
\DeclareMathOperator{\dist}{dist}
\DeclareMathOperator{\range}{range}
\DeclareMathOperator{\rank}{rank}
\DeclareMathOperator*{\argmin}{arg\,min}
\begin{document}
\title{\PaperTitle}
\ifdefined\BlindReview
  \hypersetup{pdfauthor={}}
  \author{}
\else
  \input{authors}
\fi
\markboth{}%
{Tracking Error in Periodic Zeroing Neural Networks}
\maketitle

\begin{abstract}
Reducing the velocity penalty in a zeroing neural network can
prolong accurate tracking without reducing the steady-state error.
We study this effect for periodic linear systems with continuously
differentiable data, constant rank, and an exact solution at every
instant. For any fixed positive gain, we prove that the steady-state
root-mean-square residual tends to zero with the Tikhonov parameter
$\beta$ if and only if at least one exact trajectory driven by the
minimum-norm velocity returns to its starting point after one period.
We compute the smallest displacement over all exact starting points
using one period of data. If the displacement is zero, the residual
decreases linearly with $\beta$ unless a constant solution makes it
identically zero. If the displacement is positive, it bounds the residual
away from zero for every gain and every $\beta>0$. In this case, the
state amplitude grows as $1/\beta$, and the limits of long time
and vanishing regularization do not commute. The same displacement divided by the period gives the minimum
root-mean-square speed in the instantaneous null space required
for exact periodic tracking. For a published
generalized inverse problem, the bound rules out the claimed
exponential convergence to an exact solution.
\end{abstract}

\begin{IEEEkeywords}
Periodic tracking, steady-state error, Tikhonov regularization,
time-varying matrix equations, zeroing neural networks.
\end{IEEEkeywords}

\section{Introduction}\label{sec:intro}
Computing an inverse or a generalized inverse online often requires
tracking a solution of a linear system as its coefficients change.
A zeroing neural network (ZNN) chooses the velocity of its state to
drive the equation residual toward zero~\cite{zhang,tvls}. For the
equation $M(t)d(t)=b(t)$, let $E(t)=M(t)d(t)-b(t)$. Prescribing
$\dot E=-\lambda E$ with $\lambda>0$ gives
\begin{equation}\label{eq:target}
 M\dot d=\dot b-\dot M d-\lambda E.
\end{equation}
When $M$ has a nontrivial null space, \eqref{eq:target} leaves the
velocity in that space undetermined. One way to select a unique
velocity is to penalize the speed of the state~\cite{tikh,goi}.
With $f$ denoting the right-hand side of \eqref{eq:target},
the Tikhonov-regularized network uses
\begin{equation}\label{eq:regularized}
 \dot d=\argmin_{v}\bigl\{\norm{Mv-f}^2+\beta\norm{v}^2\bigr\},
 ~~ \beta>0.
\end{equation}

The tracking problem we study arises in the computation of
time-varying $G$-outer inverses. Stanimirovi\'c~\emph{et~al.}~\cite{goi}
reported small residuals in their simulations. Their proof of
exponential convergence to an exact solution assumes that the
regularized velocity in \eqref{eq:regularized} satisfies
\eqref{eq:target}. In general, the penalty changes the velocity.
At a fixed time and state, however, this velocity approaches the
minimum-norm least-squares solution $M^\dagger f$ as $\beta$
tends to zero. Can reducing $\beta$ also make the long-term
tracking error arbitrarily small?

\begin{figure}[!t]
 \centering
 \includegraphics[width=\columnwidth]{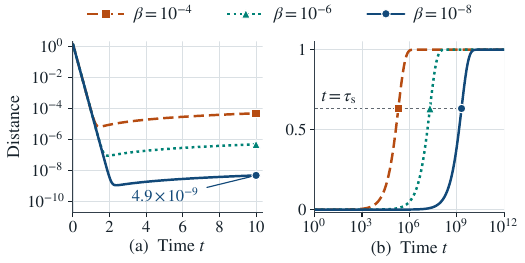}
 \caption{Distance to the solution set for $D(0)=0$ and
$\lambda=10$. Markers indicate (a) $t=10$ and (b)
$t=\tau_{\mathrm s}$, when the distance has risen to
approximately 63.2\% of its limiting value.}
 \label{fig:time}
\end{figure}

To see why the answer can be negative even for smooth periodic
inputs, consider the $3\times3$ generalized inverse problem
studied in Section~\ref{sec:small}. Fig.~\ref{fig:time} shows how
the distance to the solution set evolves over two different time
scales. In this example, the residual norm equals $\sqrt{2}$ times
the distance to the solution set. With $\lambda=10$ and
$\beta=10^{-8}$, this distance is only $4.9\times10^{-9}$ at
$t=10$. As the input repeats, the distance increases and
approaches one. Reducing $\beta$ delays the rise in error but
leaves the limiting distance unchanged.

The choice of velocity matters on two time scales. At a given
instant, whether a ZNN can realize the prescribed residual decay
depends on the compatibility of \eqref{eq:target}~\cite{song}.
A velocity component in $\ker M(t)$ has no effect on that decay,
yet it can change the state reached at the end of a cycle.
A similar issue arises in redundant manipulators. Under pseudoinverse
control, the joints can drift from cycle to cycle while the end
effector tracks a closed path exactly~\cite{shamir}. This has
motivated control laws~\cite{roberts} and neural networks~\cite{drift}
that suppress joint drift. Even with the same control law, the
joint path may close for some initial configurations and drift
for others~\cite{cycles}.

How does drift lead to tracking error if the state can move
from one exact solution to another? As we show in
Section~\ref{sec:response}, for each $\beta>0$ the regularized
network approaches a periodic motion with velocity
orthogonal to the instantaneous null space. We therefore ask
whether an exact trajectory can satisfy both requirements and,
if none can, how much error the network must incur.

We obtain two main results.
\begin{enumerate}
\item We prove that the steady-state residual vanishes as
$\beta\downarrow0$ if and only if at least one exact trajectory
closes under the minimum-norm velocity law. We test all starting
points with one least-squares problem and bound the error
from below when none yields a closed path. We further show
that the smallest displacement over one period determines
the minimum null-space motion required for exact periodic
tracking.
\item We determine the exact orders of the residual and the
state amplitude as $\beta\downarrow0$. When no such trajectory
closes, we show that the long-time and small-penalty limits
do not commute.
\end{enumerate}
We apply these results to explain the two time scales in
Fig.~\ref{fig:time} and to bound the steady-state residual in
Example~4 of~\cite{goi}.

\section{From Instantaneous Velocity to Periodic Tracking}\label{sec:response}
When the input repeats, the solution set returns to its original
position. To understand why the network state must also return
in steady state, we compare two solutions over a full period.

\subsection{Periodic Response of the Regularized Network}
Let $M(t)\in\R^{m\times n}$ and $b(t)\in\R^m$ be
continuously differentiable and $T$-periodic. We assume that $M(t)$
has constant rank and that the set
$\Sol(t)=\{x\in\R^n:M(t)x=b(t)\}$ is nonempty for every $t$.
Both $\lambda$ and $\beta$ are positive constants. We use the Euclidean norm and its induced matrix norm.

The first-order condition for \eqref{eq:regularized} gives
\begin{equation}\label{eq:network}
 (M\tr M+\beta I)\dot d=M\tr(\dot b-\dot M d-\lambda E).
\end{equation}
Since $M\tr M+\beta I$ is positive definite, \eqref{eq:network}
defines a linear differential equation with a unique global
solution from every initial state. Substituting
$\dot E=M\dot d+\dot M d-\dot b$ gives
\begin{equation}\label{eq:residual}
 M\tr(\dot E+\lambda E)+\beta\dot d=0.
\end{equation}
Thus $\dot d$ is orthogonal to $\ker M(t)$ for every $\beta>0$.
A velocity component in the null space would increase the penalty
in \eqref{eq:regularized} without improving the fit.

In particular, the state has a constant component in the common
null space $\K=\bigcap_{0\leq t\leq T}\ker M(t)$. Write $P_\K$
for the orthogonal projector onto $\K$. This component accounts
for all dependence of the limiting motion on the initial state.

\begin{lemma}\phantomsection\label{lem:period}
Equation~\eqref{eq:network} has a unique $T$-periodic solution
$d_\beta$ in $\K^\perp$. From any initial state $d(0)$, the network
converges exponentially to $d_\beta(t)+P_\K d(0)$. All initial
states give the same limiting residual $E_\beta(t)=M(t)d_\beta(t)-b(t)$.
\end{lemma}
\begin{IEEEproof}
Since $P_\K\dot d=0$, it suffices to work in $\K^\perp$.
Let $z$ be the difference of two solutions there. Subtract their
equations in \eqref{eq:residual} and premultiply by $z\tr$ to obtain
\begin{equation}\label{eq:dissipation}
 \frac{\mathrm d}{\mathrm dt}
 \bigl(\norm{Mz}^2+\beta\norm{z}^2\bigr)=-2\lambda\norm{Mz}^2.
\end{equation}
Write $V(t)$ for the quantity in parentheses. For $V(T)=V(0)$,
we must have $Mz=0$ throughout the period. The difference equation then gives
$\beta\dot z=0$. Hence $z$ is a constant in $\K\cap\K^\perp=\{0\}$.

Thus $V(T)<V(0)$ for every nonzero initial difference. By linearity
and compactness of the unit sphere $V(0)=1$ in $\K^\perp$,
$V(T)\leq\rho V(0)$ for some $\rho<1$. Since $M(T)=M(0)$, the
one-period map is a contraction in the norm $\sqrt{V(0)}$. Its unique fixed point generates $d_\beta$.
Iteration gives exponential convergence by
\eqref{eq:dissipation} and $V(t)\geq\beta\norm{z(t)}^2$.
Restoring $P_\K d(0)$ preserves the residual.
\end{IEEEproof}

We can therefore measure long-term accuracy by the root-mean-square
(RMS) residual over one period,
\begin{equation}\label{eq:rms}
 \Err(\beta)=\rms{E_\beta}
 =\left(\frac{1}{T}\int_0^T\norm{E_\beta(t)}^2\dt\right)^{1/2}.
\end{equation}
Here $\ip{u}{v}=T^{-1}\int_0^T u\tr v\dt$ defines the inner product
associated with the RMS norm $\rms{\cdot}$.

If $E_\beta\equiv0$, \eqref{eq:residual} implies $\dot d_\beta=0$.
Conversely, a constant vector that solves $M(t)d=b(t)$ for every
$t$ is a network solution with zero residual. By Lemma~\ref{lem:period},
the absence of a common constant solution gives $\Err(\beta)>0$
for each $\beta>0$. Whether this positive error can approach zero
as $\beta$ decreases depends on how the solution set moves.

\subsection{A Point on a Rotating Line}\label{sec:line}
\begin{figure}[!t]
 \centering
 \includegraphics[width=\columnwidth]{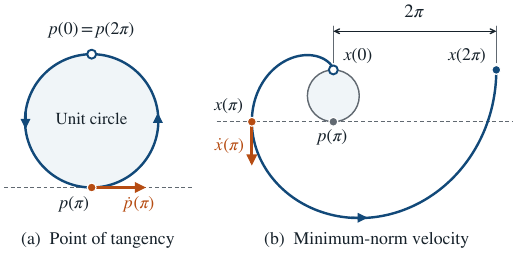}
 \caption{Two exact trajectories starting at the same point on a
 rotating line. At $t=\pi$ the velocity is (a) along the line and
 (b) normal to it. The dashed line shows its position at that instant.
 After one turn the point of tangency returns, whereas the point
 moving at minimum speed has drifted by $2\pi$. The scales differ.}
 \label{fig:line}
\end{figure}

Consider a line that rotates once around the unit circle while
remaining tangent to it. With $p(t)=(-\sin t,\cos t)\tr$ denoting
the point of contact, the equation of the line is $p(t)\tr x=1$.
A point can stay on this line simply by following $p(t)$. After
one turn it returns to its starting position [Fig.~\ref{fig:line}(a)].

Now consider the motion that minimizes the speed at each instant.
Differentiating the equation of the line gives
$p\tr\dot x=-\dot p\tr x$. This fixes the normal velocity. Any
tangential component increases the speed, so the minimum-norm
velocity is normal to the line. The point of contact moves
entirely along the line. At $p(0)$ it moves at unit speed,
while a point following the minimum-norm velocity starts from rest.

To compare the two motions, measure position along the line from
the point of contact in the direction of the unit tangent $\dot p$.
The resulting coordinate is $s=\dot p\tr x$. For the minimum-norm
motion, $\dot p\tr\dot x=0$ and $\ddot p=-p$, so
$\dot s=-p\tr x=-1$. Starting at $p(0)$ gives the path
$x(t)=p(t)-t\dot p(t)$ in Fig.~\ref{fig:line}(b).
From any initial point, $s$ decreases by $2\pi$ per turn.

Both paths stay on the line. The effect of drift on tracking
accuracy becomes clear once we require the state to return.
By \eqref{eq:residual}, the network velocity is also normal to
the line, but its state $d$ can lie off the line. With
$E=p\tr d-1$ and $s=\dot p\tr d$, the same calculation gives
\begin{equation}\label{eq:line}
 \dot s=-p\tr d=-1-E.
\end{equation}
In steady state, $s$ must return to its initial value after each
turn by Lemma~\ref{lem:period}. Integrating \eqref{eq:line} now
forces the mean residual to equal $-1$. Its RMS value is therefore
at least one for every $\lambda,\beta>0$.

The bound is attained. Direct substitution in \eqref{eq:residual}
gives $d_\beta=-(\lambda/\beta)\dot p$ and $E_\beta=-1$.
As $\beta$ decreases, the state traces a circle of increasing
radius $\lambda/\beta$ while remaining exactly one unit from the
target line.

\section{A Geometric Criterion for Vanishing Tracking Error}\label{sec:criterion}
On the rotating line, changing the starting point leaves the
drift unchanged. Can a different starting point eliminate drift
in a general periodic system? Consider two exact trajectories
driven by the minimum-norm velocity. On the line, the vector
joining them returns to its initial value after one turn.
In general, this vector can change direction over a
cycle, so the two trajectories can have different displacements.

\subsection{The Smallest Displacement Over One Period}
Along an exact trajectory, differentiating $Mx=b$ gives
$M\dot x=\dot b-\dot Mx$. The velocity of least norm is
\begin{equation}\label{eq:minimum}
 \dot x=M^\dagger(\dot b-\dot Mx),
\end{equation}
where $M^\dagger$ is the Moore--Penrose inverse. Like the velocity
in \eqref{eq:regularized}, this velocity is orthogonal to $\ker M(t)$.

Starting anywhere in $\Sol(0)$, a solution of \eqref{eq:minimum}
stays exact. Indeed, its residual $e=Mx-b$ satisfies
$\dot e=(I-MM^\dagger)(\dot Mx-\dot b)$. Consistency gives
$e\in\range M$, whereas $\dot e\perp\range M$. Hence $\norm{e}^2$
retains its initial value of zero. We say that such a trajectory
\emph{closes} if $x(T)=x(0)$. It then repeats by uniqueness and
periodicity of \eqref{eq:minimum}.

Let $g=M^\dagger b$ and choose a reference trajectory $x_r$ starting
at $g(0)$. Let the columns of $Z_0$ form an orthonormal basis of
$\ker M(0)$. Every exact initial point has the form $g(0)+Z_0a$.
By linearity, we can follow the effect of changing $a$ independently
of the reference trajectory. Integrate
\begin{equation}\label{eq:transport}
 \begin{aligned}
  \dot x_r&=M^\dagger(\dot b-\dot Mx_r), & x_r(0)&=g(0),\\
  \dot Z&=-M^\dagger\dot MZ, & Z(0)&=Z_0
 \end{aligned}
\end{equation}
together from $0$ to $T$. The trajectory from $g(0)+Z_0a$ is then
$x(t)=x_r(t)+Z(t)a$.

All these trajectories solve the same equation $Mx=b$ at every
instant. Thus the columns of $Z$ lie in $\ker M(t)$, while their
derivatives are orthogonal to it by \eqref{eq:transport}. It follows
that $\mathrm d(Z\tr Z)/\mathrm dt=0$. By constant rank the columns
remain an orthonormal basis of $\ker M(t)$. In particular, two
trajectories stay the same distance apart even as the direction
between them changes.

The displacement after one period is
\[
 x(T)-x(0)=
 \underbrace{x_r(T)-x_r(0)}_{h}+
 \underbrace{[Z(T)-Z_0]}_{H}a.
\]
Changing the starting point can cancel precisely the component of
$h$ in $\range H$. The smallest displacement is therefore
\begin{equation}\label{eq:delta}
 \delta=\min_a\norm{h+Ha}=\norm{(I-HH^\dagger)h}.
\end{equation}
An exact trajectory of \eqref{eq:minimum} closes if and only if
$\delta=0$. We can thus test every starting point by integrating
\eqref{eq:transport} once and solving one least-squares problem.
In Fig.~\ref{fig:line} the unit tangent returns to its original
direction, so $H=0$ and $\delta=\norm{h}=2\pi$.

\subsection{From Displacement to Tracking Error}
Suppose $\delta>0$. Let $a_*$ minimize \eqref{eq:delta} and set
$x_*=x_r+Za_*$. The endpoints of $x_*$ solve the same equation,
so the unit vector $n_0$ along their displacement lies in
$\ker M(0)$. To follow this direction as the null space moves,
we keep its coordinates in the basis $Z(t)$ fixed. This gives
\begin{equation}\label{eq:n}
 n_0=\frac{x_*(T)-x_*(0)}{\delta},
 ~~ n(t)=Z(t)Z_0\tr n_0.
\end{equation}
For the rotating line, $n$ is the unit tangent pointing in the
direction of drift. We use $n$ in the same way below to measure
the displacement that a periodic response must offset.

\begin{theorem}[Geometric criterion]\phantomsection\label{thm:criterion}
Under the assumptions of Section~\ref{sec:response}, for every
fixed $\lambda>0$,
\begin{equation}\label{eq:criterion}
 \lim_{\beta\downarrow0}\Err(\beta)=0
 ~\Longleftrightarrow~ \delta=0.
\end{equation}
More precisely, let $\kappa=\max_{0\leq t\leq T}\norm{M^\dagger(t)}$.
If $\delta=0$, every closed exact trajectory $x$ of
\eqref{eq:minimum} gives the bound
\begin{equation}\label{eq:upper}
 \Err(\beta)\leq\frac{\beta\kappa}{\lambda}\rms{\dot x}.
\end{equation}
If $\delta>0$, the direction $n$ in \eqref{eq:n} gives, for all
$\lambda,\beta>0$,
\begin{equation}\label{eq:lower}
 \Err(\beta)\geq
 \frac{\delta}{T\rms{(M^\dagger)\tr\dot n}}>0.
\end{equation}
\end{theorem}

\begin{IEEEproof}
Both bounds use the same observation. For any $x\in\Sol(t)$, the
residual determines only the component of $d_\beta-x$ normal to
the solution set. With $P=I-M^\dagger M$ denoting the orthogonal
projector onto $\ker M(t)$, we have
\begin{equation}\label{eq:normal}
 (I-P)(d_\beta-x)=M^\dagger M(d_\beta-x)=M^\dagger E_\beta.
\end{equation}

\emph{Upper bound.}
We first compare $d_\beta$ with any continuously differentiable
periodic solution $x$ of $Mx=b$, allowing arbitrary velocity.
One choice is $g=M^\dagger b$, since constant rank makes $M^\dagger$
continuously differentiable~\cite{golub}. Write $u=d_\beta-x$, so
$Mu=E_\beta$. Premultiplying \eqref{eq:residual} by $u\tr$ gives
\[
 \frac{1}{2}\frac{\mathrm d}{\mathrm dt}
 \bigl(\norm{E_\beta}^2+\beta\norm{u}^2\bigr)
 =-\lambda\norm{E_\beta}^2-\beta u\tr\dot x .
\]
Both $u$ and $E_\beta$ return to their initial values after one
period. Integrating and using $\ip{x}{\dot x}=0$ yields
\begin{equation}\label{eq:energy}
 \lambda\rms{E_\beta}^2
 =-\beta\ip{d_\beta-x}{\dot x}
 =-\beta\ip{d_\beta}{\dot x}.
\end{equation}

Now suppose $\delta=0$. We can choose $x$ to be a closed exact
trajectory of \eqref{eq:minimum}. Since $\dot x$ is normal to the
solution set, only the component in \eqref{eq:normal} contributes to
the first inner product in \eqref{eq:energy}. The upper bound
\eqref{eq:upper} now follows from
\[
 \lambda\rms{E_\beta}^2
 =-\beta\ip{M^\dagger E_\beta}{\dot x}
 \leq\beta\kappa\rms{E_\beta}\rms{\dot x}.
\]

\emph{Lower bound.}
When $\delta>0$, the trajectory $x_*$ fails to close, but the
direction $n$ along its displacement does return to its starting
value. To see this, the least-squares optimality condition
$H\tr(h+Ha_*)=0$ gives $Z(T)\tr n_0=Z_0\tr n_0$. Since the columns
of $Z(T)$ form an orthonormal basis of $\ker M(T)=\ker M(0)$,
we have $n(T)=Z(T)Z(T)\tr n_0=n_0=n(0)$.

As on the rotating line, measure the separation of the two
trajectories along the moving direction, $s=n\tr(x_*-d_\beta)$.
Both velocities are orthogonal to $n$, so
$\dot s=\dot n\tr(x_*-d_\beta)$. By \eqref{eq:transport} and
\eqref{eq:n}, $\dot n$ is normal to the solution set.
Hence \eqref{eq:normal} gives $\dot s=-\dot n\tr M^\dagger E_\beta$.

After a full cycle, $n$ and $d_\beta$ return to their initial
values, whereas $x_*$ has moved by $\delta n_0$. Consequently
$s(T)-s(0)=\delta$, and integration gives
\begin{equation}\label{eq:offset}
 \delta=-\int_0^T\dot n\tr M^\dagger E_\beta\dt .
\end{equation}
The deviation $M^\dagger E_\beta$ normal to the solution set
must therefore account for the full displacement. By
Cauchy--Schwarz, \eqref{eq:offset} implies
$\delta\leq T\rms{(M^\dagger)\tr\dot n}\rms{E_\beta}$.
Since $\delta>0$, we obtain \eqref{eq:lower}, completing the
proof of \eqref{eq:criterion}.
\end{IEEEproof}

\subsection{What the Criterion Implies}
By Lemma~\ref{lem:period}, the network can start anywhere,
even off the solution set. As long as one exact path closes under
\eqref{eq:minimum}, the error tends to zero with $\beta$. When
none closes, the lower bound depends only on the data, so
increasing the gain cannot remove it. For the rotating
line $M=p\tr$, $\delta=T=2\pi$, and $n=-\dot p$. Thus
$(M^\dagger)\tr\dot n=1$, so \eqref{eq:lower} gives the sharp
bound $\Err(\beta)\geq1$.

The energy identity also relates the error to the size of the
periodic state. Taking $x=g$ in \eqref{eq:energy} gives
\begin{equation}\label{eq:scale}
 \lambda\Err(\beta)^2
 \leq\beta\rms{d_\beta}\rms{\dot g}.
\end{equation}
When $\delta>0$, the left-hand side stays bounded away from zero,
so $\rms{d_\beta}$ must grow at least as fast as $1/\beta$ at fixed
gain. Thus the state at which the velocity is evaluated can itself
grow without bound as the penalty decreases.

\subsection{Minimum Null-Space Motion for Periodic Tracking}
\label{sec:nullbudget}

The lower bound in Theorem~\ref{thm:criterion} arises because
the network excludes motion in the instantaneous null space.
If we allow such motion, how much is needed to eliminate the
persistent tracking error? The displacement $\delta$ also
answers this question.

Recall that $P=I-M^\dagger M$ is the orthogonal projector
onto $\ker M(t)$. For an exact periodic trajectory $x$, we
measure the amount of null-space motion by $\rms{P\dot x}$.
To introduce this motion into the network, replace the penalty
$\beta\norm{v}^2$ in \eqref{eq:regularized} by
$\beta\norm{v-u}^2$, where $u(t)\in\ker M(t)$ is a prescribed
velocity. The resulting network satisfies
\begin{equation}\label{eq:nullnetwork}
 M\tr(\dot E+\lambda E)+\beta(\dot d-u)=0.
\end{equation}
Projecting onto the null space gives $P\dot d=u$.

We take $u$ to be continuous and $T$-periodic, with
$\int_0^T P_\K u\,\dt=0$, so that the component of the state
in $\K$ returns after each period. Since the difference of
two solutions still satisfies \eqref{eq:dissipation}, the
argument of Lemma~\ref{lem:period} gives a periodic response
with a unique residual.

\begin{corollary}[Minimum null-space speed]
\phantomsection\label{cor:nullbudget}
Under the assumptions of Section~\ref{sec:response},
\[
 \min_{\substack{x\in C^1,\ Mx=b\\x(t+T)=x(t)}}
 \rms{P\dot x}=\frac{\delta}{T}.
\]
A prescribed velocity $u_*$ attaining this minimum can be
chosen independently of $\lambda$ and $\beta$. With this
choice, the steady-state RMS residual of
\eqref{eq:nullnetwork} is $O(\beta)$ at fixed $\lambda>0$.

If $\delta>0$, every admissible $u$ and its periodic
residual $E$ satisfy
\begin{equation}\label{eq:nullbudget}
 \delta\leq T\rms{u}
 +T\rms{(M^\dagger)\tr\dot n}\rms{E},
\end{equation}
where $n$ is defined in \eqref{eq:n}.
\end{corollary}

\begin{IEEEproof}
If $\delta=0$, take a closed exact trajectory of
\eqref{eq:minimum} and set $u_*=0$. The result follows
from \eqref{eq:upper}.

Suppose $\delta>0$. Recall from the proof of
Theorem~\ref{thm:criterion} that the exact trajectory $x_*$
has displacement $\delta n(0)$ over one period, while the
unit direction $n$ returns to its starting value.

For any continuously differentiable periodic path $d$, set
$E=Md-b$ and $u=P\dot d$. As in the proof of the lower
bound, the relative coordinate $s=n\tr(x_*-d)$ satisfies
\[
 \dot s=-\dot n\tr M^\dagger E-n\tr u.
\]
Since $s(T)-s(0)=\delta$, integration and
Cauchy--Schwarz give \eqref{eq:nullbudget}. In particular,
every exact periodic path satisfies
$\rms{P\dot d}\geq\delta/T$.

To attain this bound, compensate for the displacement
uniformly over the period. Set
\[
 \widehat x(t)=x_*(t)-\frac{\delta t}{T}n(t),
 \qquad
 u_*(t)=-\frac{\delta}{T}n(t).
\]
Since $Mn=0$, the corrected path remains exact, and
$n(T)=n(0)$ gives $\widehat x(T)=\widehat x(0)$.
Moreover, $P\dot x_*=P\dot n=0$, so
$P\dot{\widehat x}=u_*$ and $\rms{u_*}=\delta/T$.
The identity
$\dot{\widehat x}=M^\dagger(\dot b-\dot M\widehat x)+u_*$
ensures that the periodic extension is continuously
differentiable. Periodicity of $\widehat x$ also gives
$\int_0^T P_\K u_*\,\dt=0$.

Finally, let $d$ be a periodic response of
\eqref{eq:nullnetwork} with $u=u_*$. Repeating the energy
argument in \eqref{eq:energy} with $x=\widehat x$ gives
\[
 \lambda\rms{E}^2
 =-\beta\ip{M^\dagger E}{\dot{\widehat x}-u_*},
\]
since $\dot{\widehat x}-u_*$ is orthogonal to $\ker M(t)$.
Thus $\rms{E}\leq(\beta\kappa/\lambda)
\rms{\dot{\widehat x}-u_*}$, as claimed.
\end{IEEEproof}

For the rotating line in Fig.~\ref{fig:line},
$\delta=T=2\pi$ and $n=-\dot p$. Hence $u_*=\dot p$,
which is precisely the velocity of the point of tangency.
With this choice, $d=p$ solves \eqref{eq:nullnetwork}
with zero residual for every $\beta>0$.

More generally, \eqref{eq:nullbudget} shows that any fixed
RMS speed budget below $\delta/T$ leaves a positive
steady-state error. We now return to the original network,
where $u=0$, and determine how the residual and the state
amplitude depend on the regularization parameter.

\section{Small-Regularization Asymptotics}\label{sec:asymptotics}
\subsection{How the Periodic State Depends on the Penalty}
For the rotating line the state grows exactly as $1/\beta$.
To see whether faster growth is possible, we first examine
the velocity law and then impose periodicity.
Solving \eqref{eq:network} for the velocity gives
\begin{equation}\label{eq:velocity}
 \dot d=R_\beta[\dot b-\dot M d-\lambda(Md-b)] ,
\end{equation}
where
\begin{equation}\label{eq:filter}
 \begin{aligned}
 R_\beta&=(M\tr M+\beta I)^{-1}M\tr\\
        &=\bigl[I+\beta(M\tr M)^\dagger\bigr]^{-1}M^\dagger .
 \end{aligned}
\end{equation}
For each positive singular value $\sigma$ of $M$, both expressions
map the left singular vector to $\sigma/(\sigma^2+\beta)$ times
the right singular vector. Both vanish on $\ker M\tr$.
Since $\norm{(M\tr M)^\dagger}\leq\kappa^2$, the second expression
has a convergent power series in $\beta$ near zero, uniformly
throughout the period.

For any fixed initial state, the endpoint after one period
therefore depends analytically on $\beta$. Write the one-period
map as $d(T)=F_\beta d(0)+a_\beta$. A periodic initial state
must also satisfy $d(T)=d(0)$. Solving for it in $\K^\perp$ gives
\begin{equation}\label{eq:fixed}
 d_\beta(0)=(I-F_\beta)^{-1}a_\beta .
\end{equation}
The matrix $I-F_\beta$ in \eqref{eq:fixed} can become singular
at $\beta=0$ even though the velocity law has a finite limit.
The next theorem gives the growth rate of the state and the
order of the residual in each case.

\begin{theorem}[Steady-state asymptotics]\phantomsection\label{thm:asymptotics}
Fix $\lambda>0$. Under the assumptions of Section~\ref{sec:response},
exactly one of the following cases holds as $\beta\downarrow0$.
\begin{enumerate}
\item If the equations share a constant solution, then
$\Err(\beta)=0$ for every $\beta>0$.
\item If $\delta=0$ and there is no constant solution, then
$d_\beta$ remains bounded and $\Err(\beta)=c_1\beta+O(\beta^2)$
for some $c_1>0$.
\item If $\delta>0$, then for some $c_0,c_2>0$,
$\Err(\beta)=c_0+O(\beta)$ and
$\rms{d_\beta}=c_2/\beta+O(1)$.
In this case $d_\beta=q/\beta+O(1)$, where $Mq=0$ and
$\norm{q(t)}$ is constant and positive.
\end{enumerate}
\end{theorem}

Why can the state grow no faster than $1/\beta$? Suppose the
state has a pole of order $m\geq1$. Its leading term must lie in
the null space of $M$, or the residual would violate
\eqref{eq:scale}. The \hyperref[app:proof]{Appendix} shows that
the next term gives an RMS residual of order $\beta^{1-m}$.
Its square then has order $\beta^{2-2m}$, while \eqref{eq:scale}
bounds it by $O(\beta^{1-m})$. Hence $m=1$.

\begin{table}[!t]
 \caption{Steady State as $\beta\downarrow0$ at Fixed Gain}
 \label{tab:cases}
 \centering
 \renewcommand{\arraystretch}{1.18}
 \begin{tabular*}{\columnwidth}{@{\extracolsep{\fill}}lcc@{}}
 \toprule
 Exact paths under \eqref{eq:minimum} & RMS residual & RMS state\\
 \midrule
 A constant path exists & $0$ & Bounded\\
 Closed paths, none constant & $\Theta(\beta)$ & Bounded\\
 No closed path & $\Theta(1)$ & $\Theta(1/\beta)$\\
 \bottomrule
 \end{tabular*}
\end{table}

For example, if $M$ has full column rank, the unique solution
$g(t)$ is periodic and the velocity constraint is automatic.
A nonconstant $g$ then gives the second row of
Table~\ref{tab:cases}. The last row is possible because a large
component in the null space does not affect $Md$ directly.
In case~3 the leading term $q$ moves with this space.
Since $q\in\K^\perp$ and $Mq=0$, a constant $q$ would have
to vanish. Thus $\dot q\not\equiv0$, and the penalty term
$\beta\dot d_\beta=\dot q+O(\beta)$ in \eqref{eq:residual}
persists as $\beta$ tends to zero. On the rotating line, for
example, $q=-\lambda\dot p$ and $\dot q=\lambda p$.

\subsection{Why a Finite Simulation Can Be Misleading}
The steady state in Theorem~\ref{thm:asymptotics} depends on
$\beta$. Simulations usually start from a fixed state, so it matters
whether we first reduce $\beta$ or first let the network approach
its periodic response. Let $E(t;\beta)$ denote the residual from
that fixed state and let $\Err_k(\beta)$ be its RMS value over
$[kT,(k+1)T]$, defined as in \eqref{eq:rms}.

\begin{corollary}[Noncommuting limits]\phantomsection\label{cor:limits}
If $\delta>0$ and the initial state is fixed independently of
$\beta$, then
\begin{equation}\label{eq:limits}
 \begin{aligned}
 \lim_{k\to\infty}\lim_{\beta\downarrow0}\Err_k(\beta)&=0,\\
 \lim_{\beta\downarrow0}\lim_{k\to\infty}\Err_k(\beta)&=c_0>0,
 \end{aligned}
\end{equation}
where $c_0$ is the limit in Theorem~\ref{thm:asymptotics}.
\end{corollary}
\begin{IEEEproof}
First fix $k$. Since $R_\beta\to M^\dagger$ uniformly, continuous
dependence on the coefficients of \eqref{eq:velocity} gives uniform
convergence on $[0,(k+1)T]$ to the solution with $R_\beta$ replaced
by $M^\dagger$ and the same initial state. Its residual $E^{(0)}$
satisfies $M\tr(\dot E^{(0)}+\lambda E^{(0)})=0$. Thus
$\dot E^{(0)}+\lambda E^{(0)}$ is orthogonal to
$E^{(0)}\in\range M$, giving
$\norm{E^{(0)}(t)}=e^{-\lambda t}\norm{E^{(0)}(0)}$.
Integrating over the chosen period gives
\[
 \lim_{\beta\downarrow0}\Err_k(\beta)
 =e^{-\lambda kT}
 \sqrt{\frac{1-e^{-2\lambda T}}{2\lambda T}}\,
 \norm{E^{(0)}(0)}.
\]
Letting $k\to\infty$ gives the first limit in \eqref{eq:limits}.
For fixed $\beta>0$, Lemma~\ref{lem:period} gives
$\Err_k(\beta)\to\Err(\beta)$ as $k\to\infty$.
The second limit follows from Theorem~\ref{thm:asymptotics}.
\end{IEEEproof}

Thus, on any fixed interval, the residual norm can follow the
prescribed exponential decay to arbitrary accuracy. If the initial
state is exact, the residual can remain small over the entire
interval even when the steady-state error has a positive lower
bound.

\section{Tracking Time-Varying Generalized Inverses}\label{sec:goi}
We now use Fig.~\ref{fig:time} to quantify how long the initial
accuracy in Corollary~\ref{cor:limits} can last. We then return to
the larger problem in~\cite{goi}, where one moving direction in the
null space suffices to bound the error.

Given time-varying matrices $A$, $B$, and $C$, the $G$-outer inverse
problem in~\cite{goi} seeks a matrix $D$ satisfying
\begin{equation}\label{eq:goi}
 ADA=A,~~ DAB=B,~~ CAD=C.
\end{equation}
Each equation is linear in $D$. Stack the columns of $D$ to form
$d=\operatorname{vec}(D)$ and vectorize each residual block in
the same way. In matrix notation the operator $M$ maps $H$ to
$(AHA,HAB,CAH)$, and $b=(A,B,C)$. The squared residual norm is the sum of the squared Frobenius
norms of the three residual blocks. With this $M$ and $b$,
\eqref{eq:network} is the ZNNGOI model of~\cite[eq.~(II.10)]{goi}.

In both examples the inputs are smooth and periodic, and an exact
solution exists at every instant. It follows from \eqref{eq:goi}
that $\rank(AB)=\rank B$ and $\rank(CA)=\rank C$ throughout.

\subsection{How Long Can Accurate Tracking Last?}\label{sec:small}
Let $e_i$ denote the standard basis vectors of $\R^3$ and take
\[
 A=\begin{bmatrix}
  1&0&0\\
  0&\cos t&\sin t\\
  0&0&0
 \end{bmatrix},~~ B=e_1,~~ C=e_2\tr.
\]
Set $r=(0,\cos t,\sin t)\tr$ and $n=\dot r$, so $\dot n=-r$.
Then $AB=e_1$, $CA=r\tr$, and $D_*=A\tr$ is a periodic solution
of \eqref{eq:goi}. The three homogeneous equations give
$\ker M=\operatorname{span}\{ne_2\tr,e_1e_3\tr,ne_3\tr\}$,
so $\rank M=6$ at every time.

The second column of any exact solution has the
form $De_2=r+vn$. Its last two entries lie on a rotating tangent,
just as in Fig.~\ref{fig:line}. To follow the motion relative to
this line, write $u=r\tr De_2$ and $v=n\tr De_2$. Exact tracking
requires $u=1$. Since $ne_2\tr\in\ker M$, both the minimum-norm
velocity and the regularized velocity satisfy $n\tr\dot D e_2=0$.
Thus $\dot v=-u$. Along every exact trajectory of
\eqref{eq:minimum}, $v$ decreases by $2\pi$ per cycle, so
Theorem~\ref{thm:criterion} gives a positive lower bound on
$\Err(\beta)$ for every gain and penalty.

To understand the apparent accuracy in Fig.~\ref{fig:time}(a),
start the network from $D(0)=0$. We seek a solution of the form
\begin{equation}\label{eq:ansatz}
 D=xe_1e_1\tr+(ur+vn)e_2\tr.
\end{equation}
The corresponding residual blocks in \eqref{eq:goi} are
\[
 \begin{aligned}
  R_A&=(x-1)e_1e_1\tr+(u-1)e_2r\tr,\\
  R_B&=(x-1)e_1,~~ R_C=(u-1)e_2\tr .
 \end{aligned}
\]
Differentiating $R_A$ introduces a term $(u-1)e_2n\tr$.
This term contributes zero to $M\tr\dot E$ because $An=0$.
Equating the components along $e_1e_1\tr$, $re_2\tr$, and $ne_2\tr$
in \eqref{eq:residual} now gives
\begin{equation}\label{eq:three}
 \begin{aligned}
 (2+\beta)\dot x&=-2\lambda(x-1),\\
 (2+\beta)\dot u&=-2\lambda(u-1)+\beta v,\\
 \dot v&=-u.
 \end{aligned}
\end{equation}
With zero initial data, the resulting $D$ satisfies the full
network equation. Uniqueness thus verifies \eqref{eq:ansatz}.

For small $\beta$, the term $\beta v$ is initially negligible,
and both $x$ and $u$ approach one at a rate close to $\lambda$.
Once $u$ is close to one, however, $\dot v$ is close to $-1$.
The decrease in $v$ does not appear directly in any of the three
residual blocks. Its effect on the error becomes apparent only
as the term $\beta v$ drives $u$ away from one.

For the $(u,v)$ subsystem, the characteristic polynomial is
\mbox{$(2+\beta)\mu^2+2\lambda\mu+\beta$}. Both roots have negative real
parts for all $\lambda,\beta>0$, so
$(x,u,v)\to(1,0,-2\lambda/\beta)$. Every exact solution has
$De_1=e_1$ and $r\tr De_2=1$. Setting $x=u=1$ in
\eqref{eq:ansatz} satisfies all three equations without changing
$v$ and gives the nearest exact solution. Hence
\begin{equation}\label{eq:distance}
 \dist(d(t),\Sol(t))=\sqrt{(x-1)^2+(u-1)^2}
 \longrightarrow 1.
\end{equation}
The residual blocks give $\norm{E(t)}^2=2\dist(d(t),\Sol(t))^2$,
so $\Err(\beta)=\sqrt{2}$. Both limits hold for every initial state
by Lemma~\ref{lem:period}, since translation by a vector in $\K$
preserves $\Sol(t)$.

To recover the two time scales, let
$\omega=\sqrt{\lambda^2-\beta(2+\beta)}$ for sufficiently small
$\beta$. The slow and fast roots are
$\mu_{\mathrm s,\mathrm f}=(-\lambda\pm\omega)/(2+\beta)$,
respectively. Solving \eqref{eq:three} gives
\begin{equation}\label{eq:closed}
 \begin{aligned}
 x(t)&=1-\exp\bigl(-2\lambda t/(2+\beta)\bigr),\\
 u(t)&=\frac{\lambda}{\omega}
 \bigl(e^{\mu_{\mathrm s}t}-e^{\mu_{\mathrm f}t}\bigr).
 \end{aligned}
\end{equation}
Equations~\eqref{eq:distance} and \eqref{eq:closed} give the curves
in Fig.~\ref{fig:time}. As $\beta$ decreases, the fast root tends
to $-\lambda$, while the slow root is
$\mu_{\mathrm s}=-\beta/(\lambda+\omega)$. Thus the initial
approach takes place on a time scale of $1/\lambda$, whereas the
subsequent rise in error has time constant
\begin{equation}\label{eq:slow}
 \tau_{\mathrm s}=\frac{1}{|\mu_{\mathrm s}|}
 =\frac{\lambda+\omega}{\beta}\sim\frac{2\lambda}{\beta}.
\end{equation}

For $\lambda=10$ and $\beta=10^{-8}$, the two time constants
are approximately $0.1$ and $2\times10^9$. At $t=10$ the fast
transient has decayed, while the slow exponential is still close
to one. The distance is then only $4.9\times10^{-9}$. At
$t=\tau_{\mathrm s}$ it is already about $0.632$ and continues
to increase toward one. Equation~\eqref{eq:slow} explains the
shift of the curves in Fig.~\ref{fig:time}(b) as $\beta$ decreases.

\subsection{Revisiting a Published Example}\label{sec:published}
In Example~4 of Stanimirovi\'c~\emph{et~al.}~\cite[Sec.~IV-D]{goi},
the authors used $\lambda=10$, $\beta=10^{-8}$, and $D(0)=0$ on
$[0,10]$. We follow the same input over successive cycles of length
$T=2\pi$. With $\one_k$ denoting a $k$-vector of ones, the data are
\begin{equation}\label{eq:data}
 A=p\one_3\tr,~~ B=q\one_2\tr,~~ C=\one_4w\tr,
\end{equation}
where $p_j=1+\sin(t)/j$ and $w_j=j+\sin t$ for $1\leq j\leq10$,
and $q_i=i-\cos t$ for $1\leq i\leq3$. Since
$\alpha=\one_3\tr q=6-3\cos t>0$ and $w\tr p>0$,
$D_*=qw\tr/(\alpha w\tr p)$ is a periodic exact solution.
The last two homogeneous equations require $Hp=0$ and
$\one_3\tr H=0$, which also imply $AHA=0$. Thus $\ker M$
consists of maps from $p^\perp$ to $\one_3^\perp$ extended by zero
on $p$. Its dimension is $9\cdot2=18$ and $\rank M=30-18=12$.

We need only one direction in this 18-dimensional null space
along which every exact trajectory of \eqref{eq:minimum} drifts.
To find it, write $p=a+h\sin t$ with $a=\one_{10}$ and $h_j=1/j$.
The vector $p$ moves in the plane spanned by $a$ and $h$. In this
plane rotate $p/\norm{p}$ through $90^\circ$ in the direction from
$a$ toward $h$ to obtain a unit vector $n$. Put
$\Delta=\sqrt{\norm{a}^2\norm{h}^2-(a\tr h)^2}$.
The signed area spanned by $p$ and $\dot p$ is $\Delta\cos t$,
so the angular velocity of $p$ is $\Delta\cos t/\norm{p}^2$ and
$\dot n=-\Delta p\cos t/\norm{p}^3$.

Take $c=(-1,0,1)\tr$. Since $n\tr p=0$ and $\one_3\tr c=0$,
$cn\tr$ is a periodic null direction. Track the coordinate
$s=c\tr Dn$. Both the regularized network and an exact trajectory
of \eqref{eq:minimum} satisfy $c\tr\dot Dn=0$, so
$\dot s=c\tr D\dot n$. By \eqref{eq:data}, the second residual
block is $R_B=DAB-B=(\alpha Dp-q)\one_2\tr$. Using $c\tr q=2$
gives
\begin{equation}\label{eq:drift}
 \dot s=-\Delta f(t)\left(2+\tfrac12 c\tr R_B\one_2\right),
 ~~ f(t)=\frac{\cos t}{\alpha\norm{p}^3}.
\end{equation}
As in \eqref{eq:line}, the first term describes the motion under
exact tracking and the second measures the effect of the residual.

As $p$ retraces its path, $n$ rotates back through the same angles.
The two contributions to the drift would cancel if they carried
the same weight. At $t$ and $\pi-t$ modulo $2\pi$, however, $p$
is unchanged while $\cos t$ changes sign, so the weights
$1/\alpha$ differ. Pairing these times and denoting the mean over
one period by an overbar gives
\[
 \bar f
 =\overline{\frac{3\cos^2 t}
 {(36-9\cos^2 t)\norm{p}^3}}>0 .
\]
For an exact path under \eqref{eq:minimum}, $R_B=0$. Hence \eqref{eq:drift} gives
$s(T)-s(0)=-2\Delta T\bar f<0$ for every starting point.
Since $n(T)=n(0)$, none of these paths closes.

In the periodic steady state, $s$ must have zero net change.
Averaging \eqref{eq:drift} gives $\overline{f c\tr R_B\one_2}=-4\bar f$.
Since $\norm{c\one_2\tr}_F=2$, Cauchy--Schwarz gives
$4\bar f\leq2\rms{f}\rms{R_B}$, which yields
\begin{equation}\label{eq:published}
 \Err(\beta)\geq\rms{R_B}\geq\frac{2\bar f}{\rms{f}}
 \approx0.60666.
\end{equation}
Here $\rms{R_B}$ is the RMS Frobenius norm of the second block.
The bound holds for every $\lambda,\beta>0$. We evaluated
the two integrals in \eqref{eq:published} using the periodic
trapezoidal rule with 2048 equally spaced nodes.

For these data, Lemma~\ref{lem:period} gives exponential
convergence to a periodic orbit. The bound in \eqref{eq:published}
rules out convergence to an exact $G$-outer inverse as stated
in~\cite[Th.~2]{goi}. The distinction arises in the passage
from (II.7) to (II.10) in~\cite{goi}, where regularization adds
the term $\beta\dot d$ in \eqref{eq:residual}.

\section{Conclusion}\label{sec:conclusion}

In Fig.~\ref{fig:time}, a smaller penalty delays the loss of
accuracy while the limiting distance stays equal to one. For the
periodic systems studied here, one period of data suffices to
determine whether the steady-state error can be made arbitrarily
small. If no exact trajectory closes under the minimum-norm
velocity law, the smallest displacement yields a positive lower
bound independent of both the gain and the penalty.

The same displacement also determines the minimum
null-space motion needed for exact periodic tracking.
Its ratio to the period gives the smallest RMS speed
that compensates for the accumulated drift.

\section*{Acknowledgment}
The authors used ChatGPT to check the original convergence
argument and the proofs in this paper.
The authors take full responsibility for this work.


\input{references}
\input{appendix}

\end{document}

%% file: authors.tex
\hypersetup{pdfauthor={Kang Liu, Quanen Wu, Zhan Sun, and Bohao Qu}}
\author{Kang Liu, Quanen Wu, Zhan Sun, and Bohao Qu%
\thanks{Kang Liu is with the School of Future Technology, Xi'an Jiaotong
University, Xi'an, China, and also with the Centre for Frontier AI
Research (CFAR), Agency for Science, Technology and Research (A*STAR),
Singapore 138632 (e-mail: \href{mailto:kanyo@foxmail.com}{kanyo@foxmail.com}).
\emph{(Corresponding author: Kang Liu.)}}%
\thanks{Dongrui Wang is with the School of Electrical Engineering, Xi'an Jiaotong University, Xi'an, China}
\thanks{Quanen Wu is with the Department of Applied Mathematics, The Hong
Kong Polytechnic University, Hong Kong.}%
\thanks{Zhan Sun is with the School of Integrated Circuits, Huazhong University
of Science and Technology, Wuhan 430074, China.}%
\thanks{Bohao Qu is with the Centre for Frontier AI Research (CFAR), Agency
for Science, Technology and Research (A*STAR), Singapore 138632.}}


%% file: appendix.tex
\appendix[Proof of Theorem~\ref{thm:asymptotics}]\label{app:proof}
\subsection{Expansion of the Periodic State}
We first justify the analytic dependence used in
Section~\ref{sec:asymptotics}. Append a constant coordinate $1$
to $d$ in \eqref{eq:velocity} to obtain a homogeneous linear
system. By \eqref{eq:filter}, its coefficient matrix is analytic
in $\beta$ on a small complex disk about zero and uniformly
bounded there by some $C$ for $0\leq t\leq T$. In the series
obtained by successive integration, the $j$th term of the
fundamental matrix has norm at most $(CT)^j/j!$~\cite{peano}.
Uniform convergence gives analyticity of the fundamental matrix
and hence of $F_\beta$ and $a_\beta$. The differential equation
also gives analyticity of the time derivative of the fundamental
matrix.

On $\K^\perp$, the contraction in the proof of Lemma~\ref{lem:period}
makes $I-F_\beta$ invertible for $\beta>0$. Its determinant
is analytic and can have at most a finite-order zero at the
origin. By Cramer's rule, each component of $d_\beta(0)$ in
\eqref{eq:fixed} is a quotient of analytic functions. Thus the periodic state
either extends analytically to zero or has a pole of finite
order. Propagating the initial state by the fundamental matrix
gives the expansion uniformly over a period, for both the state
and its time derivative.

\subsection{Why the Pole Can Only Be Simple}
Suppose that $d_\beta$ has a pole of order $m\geq1$, so that
\begin{equation}\label{eq:pole}
 d_\beta=\beta^{-m}q+O(\beta^{1-m}),~~ q\not\equiv0 .
\end{equation}
Substituting \eqref{eq:pole} in the energy estimate
\eqref{eq:scale} gives
\begin{equation}\label{eq:cap}
 \lambda\rms{E_\beta}^2
 \leq\beta\rms{d_\beta}\rms{\dot g}=O(\beta^{1-m}).
\end{equation}
If $Mq\not\equiv0$, the squared RMS residual would have order
$\beta^{-2m}$, contradicting \eqref{eq:cap}. The leading term of
the state must therefore lie in the instantaneous null space.

The term of order $\beta^{-m}$ thus drops out of $E_\beta$.
Write
$E_\beta=\beta^{1-m}e_0+O(\beta^{2-m})$, initially allowing
$e_0\equiv0$. Comparing the coefficients of $\beta^{1-m}$ in
\eqref{eq:residual} gives
\begin{equation}\label{eq:leading}
 M\tr(\dot e_0+\lambda e_0)+\dot q=0.
\end{equation}
If $e_0\equiv0$, then $q$ is constant. Since $Mq=0$, such a
constant would belong to $\K$. Yet $d_\beta$ and therefore $q$
lie in $\K^\perp$, contradicting \eqref{eq:pole}. It follows that
$\rms{e_0}>0$, so the squared RMS residual has order
$\beta^{2-2m}$. For $m>1$ this exceeds the order allowed by
\eqref{eq:cap}. Thus
$m=1$, $d_\beta=q/\beta+O(1)$, and $E_\beta=e_0+O(\beta)$.
Moreover, \eqref{eq:leading} makes $\dot q$ orthogonal to
$\ker M(t)$. Hence $q\tr\dot q=0$ and $\norm{q(t)}$ is a positive
constant.

If $\delta>0$, \eqref{eq:lower} and \eqref{eq:scale} force the
state to be unbounded. Conversely, the positive error limit in
the pole case rules out $\delta=0$ by \eqref{eq:upper}. This
establishes case~3 with $c_0=\rms{e_0}$ and $c_2=\rms{q}$.

\subsection{Error Decay When a Closed Path Exists}
If $\delta=0$, the periodic state is analytic. Write
$d_\beta=x_0+\beta x_1+O(\beta^2)$. The upper bound
\eqref{eq:upper} gives $Mx_0=b$. Passing to the limit in
$P\dot d_\beta=0$ gives $P\dot x_0=0$. Thus $x_0$ is itself
a closed exact trajectory of \eqref{eq:minimum}.

Now $E_\beta=\beta e_1+O(\beta^2)$ with $e_1=Mx_1$. Matching
the first-order terms in \eqref{eq:residual} gives
$M\tr(\dot e_1+\lambda e_1)+\dot x_0=0$.
If $e_1\equiv0$, then $\dot x_0=0$, so $x_0$ is a common constant
solution. In that case $\Err(\beta)=0$ for every $\beta>0$ by
Section~\ref{sec:response}. If no common constant solution exists,
$e_1$ must therefore be nonzero, giving $c_1=\rms{e_1}>0$.
This proves cases~1 and~2. \hfill\IEEEQED